\documentclass[12pt]{amsart}
\usepackage{amsmath,amsfonts,amssymb}
\numberwithin{equation}{section}

\newtheorem{theorem}{Theorem}[section]
\newtheorem{lemma}[theorem]{Lemma}
\newtheorem{corollary}[theorem]{Corollary}
\newtheorem{proposition}[theorem]{Proposition}

\newtheorem{definition}[theorem]{Definition}

\DeclareMathOperator{\Det}{Det} \DeclareMathOperator{\Tr}{Tr}
\DeclareMathOperator{\Ad}{Ad}

\DeclareMathOperator{\Diag}{Diag}

\title [Metaplectic covariance...]{ Metaplectic covariance of the complex Weyl correspondence and applications}
\author {Benjamin Cahen}
\address{Universit\'e de Lorraine, Site de Metz, UFR-MIM,
D\'epartement de math\'ematiques,
B\^atiment A,
3 rue Augustin Fresnel, BP 45112,
57073 METZ Cedex 03, France.}
\email{benjamin.cahen@univ-lorraine.fr}


\begin{document}

\maketitle

\begin{abstract} We introduce the complex Weyl correspondence and its properties. In particular, we show that the complex Weyl correspondence is covariant with respect to
the metaplectic representation of the symplectic group and also with respect to the extended
metaplectic representation of the non-homogeneous symplectic group (the Jacobi group).
As an application, we study the complex Weyl symbols of the differential representation operators of the metaplectic representation and of the extended
metaplectic representation. This allows us to connect these representations to some coadjoint orbits of the corresponding groups in the spirit of the Kirillov-Kostant method of orbits.
Also, we investigate invariance properties of the complex Weyl symbols of some differential operators.
\end{abstract}

\vspace{1cm}

\section {Introduction} \label{sec:intro}
This paper is part of a program to study some quantization maps such as Berezin correspondence \cite{Be1,Be2}, Weyl correspondence \cite{Fo} or, more generally,
Stratonovich-Weyl correspondence \cite{GB, GVS, St} and invariant symbolic calculus \cite{AU1}
in connection with unitary representations of Lie groups, see in particular \cite{CaDGA, CaPad, CaRiv, CaPad2, CaTs}.

Here we are concerned with the complex Weyl correspondence \cite{AU1, CaTo, CaTs}.
The complex Weyl correspondence $W$ associates operators on the Fock space $\mathcal F$ with functions on ${\mathbb C}^n$ and can be obtained by translating the classical Weyl correspondence between functions on  ${\mathbb R}^{2n}$ and operators on $L^2({\mathbb R}^n)$ by using the Segal-Bargmann transform or, more directly, from a Stratonovich-Weyl quantizer involving a generic representation (that is, a unitary irreducible non-degenerate representation) of the $(2n+1)$-dimensional
(real) Heisenberg group $H_n$ on $\mathcal F$ \cite{CaComp}.

On the other hand, we consider the metaplectic representation, 
a (projective) unitary representation of the symplectic group $Sp(n,{\mathbb R})$ which plays an important role in very different aeras of mathematics such as number theory (automorphic forms) and mathematical physics (quantum mechanics).

Let $S:=SU(n,n)\cap Sp(n,{\mathbb C})$. Then $S$ is a subgroup of $SU(n,n)$ which is isomorphic to $Sp(n,{\mathbb R})$ \cite[p. 175]{Fo}.  The group $S$ acts naturally on $H_n$ 
hence on the generic representations  of $H_n$ on  $\mathcal F$.
Denoting by $k\cdot \rho$  the action of 
$k\in S$ on the generic representation $ \rho$ of $H_n$
we see that $k\cdot  \rho$
and $\rho$ are unitarily equivalent representations. Then there exists a unitary operator $\sigma(k)$ on $\mathcal F$ (defined up to a unit scalar) such that 
\begin{equation}\label{eq:inter}(k\cdot  \rho)(h)\sigma(k)=\sigma(k) \rho(h)\end{equation}
for each $h\in H_n$. The map $\sigma$ is called the \textit{metaplectic representation} of $S$.

The covariance property of $W$ with respect  to $\sigma$ says that 
we have
\begin{equation}\label{eq:cov}W(\sigma(k)^{-1}A\sigma (k))(z)=W(A)(k z).
\end{equation}
for $A$ operator on $\mathcal F$, $k\in S$ and $z\in {\mathbb C}^n$. 
It is well-known that the classical Weyl correspondence is covariant with respect to the metaplectic
representation and that the covariance property determines the metaplectic
representation in some sense, see \cite[Chap. 2, Th. 2 and Prop. 20]{CR1} for instance. Here,
we recover these results by expressing Eq. \ref{eq:inter} and Eq. \ref{eq:cov} in terms of the kernel of $\sigma(k)$, $k\in S$. More precisely, we show that Eq. \ref{eq:inter} and Eq. \ref{eq:cov} are equivalent to the same functional equation involving the kernel of $\sigma(k)$
(Section \ref{sec:6}).

We can form the semi-direct product $G:=H_n\rtimes S$ which is called the (multi-dimensional) Jacobi group \cite{Bern} and consider the extended
metaplectic representation $\pi$ of $G$ defined by
\begin{equation*}\pi(h,k)=\rho(h)\sigma(k),\quad \quad h\in H_n, k\in S.\end{equation*}
Then we prove that $W$ is also covariant with respect to $\pi$ (for a suitable action of $G$ on 
${\mathbb C}^n$). As a consequence, we interpret $W$ as a Stratonovich-Weyl correspondence for the triple $(G, {\mathbb C}^n, \pi)$, see \cite{GB}. Another consequence of covariance is that we can use $W$ in order to connect $\pi$ to a coadjoint orbit of $G$, see Section \ref{sec:8}.

On the other hand, consider the operator $H:=-\Delta+x^2$ on $L^2({\mathbb R}^n)$ where
$\Delta$ denotes the Laplacian. Then $H$ has classical Weyl symbol $x^2+ y^2$ and it is known that the classical Weyl symbol of an operator which is a function of $H$ can be written as
another function (or distribution) of $x^2+ y^2$ \cite{Der1}. For instance, the classical Weyl symbol of the resolvent of $H$ can be explicitely described as a function of $x^2+ y^2$ \cite{Der2}. The same property also holds for
some other quadratic operators, see \cite {Der1}. 

Here we emphasize that such phenomena can be explained by the covariance property of
$W$ with respect to $\sigma$. The point is that if the element $k\in S$ leaves the function
$W(d\sigma(X))$ invariant for some element $X$ in the Lie algebra of $S$ then $k$ also
leaves $W(\varphi(d\sigma(X)))$ invariant for polynomials or more generally analytic functions  $\varphi$, see Section \ref{sec:9}. Taking Invariant Theory into account, this kind
of considerations can be used to get some information on $W(\varphi(d\sigma(X)))$ in various cases (Section \ref{sec:9}).

This paper is organized as follows. In Section \ref{sec:2}, we review some generalities about the generic representations of $H_n$. Then we introduce the complex Weyl correspondence $W$ (Section \ref{sec:3}), the metaplectic representation of $S$ and the extended metaplectic representation of $G$ (Section \ref{sec:4}). The connection between $W$ and the classical Weyl correspondence is described in Section \ref{sec:5}. Then we give a simple proof of the covariance of $W$ with respect to $\sigma$ and $\pi$ for trace class operators on 
$\mathcal F$  (Section \ref{sec:6}) and for differential operators with polynomial coefficients on $\mathcal F$ (Section \ref{sec:7}). The last two sections
(Section \ref{sec:8} and Section \ref{sec:9}) are devoted to the above mentioned applications of covariance.

\section {Representations of the Heisenberg group} \label{sec:2}
Here we introduce
the Bargmann-Fock
model for the unitary irreducible (non-degenerate)
representations of the Heisenberg group, see \cite{Fo}. We follow more or less the presentation
of \cite{CaComp}, see also \cite{CaTo, CaTs} .

For each $z,\,w \in {\mathbb C}^{n}$, we denote $zw:=\sum_{k=1}^nz_kw_k$. For each $z, z',w,w'\in {\mathbb C}^{n}$, let
\begin{equation*}\omega
((z,w),(z',w'))=\tfrac{i}{2}(zw'-z'w).
\end{equation*}

Then the $(2n+1)$-dimensional real Heisenberg group is 
\begin{equation*}H_n:=\{((z,{\bar
z}),c)\,:\,z\in {\mathbb C}^n, c\in {\mathbb R}\}\end{equation*} 
equipped with the
multiplication law
\begin{equation*}((z,{\bar
z}),c)\cdot ((z',{\bar z'}),c')=((z+z',{\bar z}+{\bar
z'}),c+c'+\tfrac{1}{2}\omega ((z,{\bar z}),(z',{\bar
z'}))).\end{equation*}

Let $\lambda>0$. By the Stone-von Neumann
theorem, there exists a unique (up to unitary equivalence) unitary
irreducible representation $\rho_{\lambda}$ of $H_n$ whose restriction to the center
of $H_n$ is the character $((0,0),c)\rightarrow e^{i\lambda c}$
\cite{Tay}. 
The Bargmann-Fock realization of $\rho_{\lambda}$ is defined as follows \cite{Barg}. 

Let ${\mathcal F}_{\lambda}$ be the Hilbert space of all holomorphic functions $f$
on ${\mathbb C}^n$ such that \begin{equation*}\Vert f\Vert^2
:=\int_{{\mathbb C}^n} \vert f(z)\vert^2\, e^{-\lambda \vert
z\vert^2/2}\,d\mu_{\lambda} (z) <+\infty\end{equation*} where
 $d\mu_{\lambda}(z):=(2\pi
)^{-n}{\lambda}^n\,dm(z)$. Here we write $z=x+iy$ with $x$ and $y$ in ${\mathbb
R}^n$ and $dm(z):= dx\,dy$ is the standard Lebesgue measure on ${\mathbb
C}^n$.

Then 
\begin{equation*}({\rho}_{\lambda}(h)f)(z)=\exp \left(i\lambda c_0+\tfrac{\lambda}{2}{\bar z_0}z-\tfrac{\lambda}{4}\vert z_0\vert^2\right)\,f(z- z_0) \end{equation*}
for each $h=((z_0,{\bar z_0}), c_0)\in H_n$ and $z\in {\mathbb C}^n$.

For each $z\in {\mathbb C}^n$, define the \textit {coherent state}
$e_z(w)=\exp (\lambda{\bar z}w/2)$. Then we have the reproducing property
$f(z)=\langle f,e_z\rangle$ for each $f\in {\mathcal
F}_{\lambda}$.

Let $A$ be an operator on ${\mathcal
F}_{\lambda}$. Then we have
\begin{align*}
A\,f(z)&=\langle A\,f\,,\,e_z \rangle 
  =\langle f\,,\,A^{\ast}\,e_z\rangle  \\
&=\int _{{\mathbb C}^n}\,f(w)\overline {A^{\ast}\,e_z(w)}\,e^{-\lambda \vert
w\vert^2/2}\,d\mu_{\lambda} (w) \\
&=\int _{{\mathbb C}^n}\,f(w)\overline {\langle A^{\ast}\,e_z,e_w\rangle}\,e^{-\lambda \vert
w\vert^2/2}\,d\mu_{\lambda} (w) \\
&=\int _{{\mathbb C}^n} \,f(w)\,\langle Ae_w,e_z\rangle \,e^{-\lambda \vert
w\vert^2/2}\,d\mu_{\lambda}(w).\\ 
\end{align*}
Hence the
kernel of $A$ is the function
\begin{equation} k_A(z,w)=\langle Ae_w,e_z\rangle .\end{equation}

\section {The complex Weyl correspondence} \label{sec:3}
Here we review the construction of the complex Weyl correspondence from a 
Stratonovich-Weyl quantizer \cite{AU1, CaTo, GB}.

We consider the parity operator $R$ on ${\mathcal F}_{\lambda}$ defined by
\begin{equation*}(Rf)(z)=2^nf(-z) \end{equation*}
and we define
\begin{equation*}\Omega(z):=\rho_{\lambda}((z,{\bar z}),0)R\rho_{\lambda}((z,{\bar z}),0)^{-1} \end{equation*} for each $z\in {\mathbb C}^n$. 
Then we have
\begin{equation}\label{eq:om}(\Omega(z)f)(w)=2^n\exp \left({\lambda}(w{\bar z}-\vert z\vert^2)\right) f(2z-w) \end{equation}
for each $z, w\in {\mathbb C}^n$ and $f\in {\mathcal F}_{\lambda}$. 
The map $\Omega$ is called a \textit{Stratonovich-Weyl quantizer}.
Thus for each trace class operator $A$ on ${\mathcal F}_{\lambda}$, we define 
\begin{equation*} W(A)(z):=\Tr(A\Omega(z))\end{equation*}
for each $z \in {\mathbb C}^n$.

Then we have the following integral formula for $W$.

\begin{proposition} \label{prop:intW} For each trace class operator $A$ on ${\mathcal F}_{\lambda}$
and each $z \in {\mathbb C}^n$, we have
\begin{equation} \label{eq:intWsym}
W(A)(z)=2^n\int_{{\mathbb C}^n}k_A(z+w,z-w)\exp \left(\tfrac{\lambda}{2}\left(-z{\bar z}-w{\bar w}+z{\bar w}-{\bar z}w\right)\right) d\mu_{\lambda}(w).\end{equation}
\end{proposition}

\begin{proof} See see \cite{CaTs, CaTo} and also \cite[Example 2.2 and Example 4.2]{AU1}.
\end{proof}

This integral formula can be used to extend $W$ to wider classes of operators. 
Here we focus on differential operators on ${\mathcal F}_{\lambda}$ with polynomial coefficients.

We use the standard multi-index notation. If $p=(p_1,p_2,\ldots,p_n)\in {\mathbb N}^n$, we set $z^{p}=z_1^{p_1}z_2^{p_2}\dots z_n^{p_n}$, $\vert p\vert=p_1+
p_2+\dots+p_n$, $p!=p_1!p_2!\dots p_n!$. Also, we say that $p\leq q$
if $p_k\leq q_k$ for each $k=1,2,\ldots, n$ and, in this case, we denote
$\tbinom{q}{p}=\tfrac{q!}{p!(q-p)!}$.

\begin{proposition}\label{prop:Wdiff}
For each $p,q \in {\mathbb N}^n$, let $A_{pq}:=z^p(\frac{\partial}{\partial z})^q$. Then the integral in Eq. \ref{eq:intWsym} is convergent and we have 
\begin{equation*}W(A_{pq})(z)=2^{-\vert q\vert} \sum_{k\leq p,q}(-1)^{\vert k \vert}\frac{p!\,q!}{k!(p-k)!(q-k)!}\lambda^{\vert q \vert-\vert k\vert}z^{p-k}{\bar z}^{q-k}.\end{equation*}
\end{proposition}

\begin{proof} The proof can be found in \cite{CaTo}. We sketch it briefly here. Let $p,q \in {\mathbb N}^n$ and let $f\in {\mathcal F}_{\lambda}$. We start from the reproducing property
\begin{equation*} f(z)= \langle f, e_z\rangle=\int_{{\mathbb C}^n}f(w)
e^{\lambda z{\bar w}/2}
e^{-\lambda\vert
w\vert^2/2}d\mu_{\lambda}(w)\end{equation*}
for each $z\in {\mathbb C}^n$. By differentiating this relation, we get
\begin{equation*} z^p \left(\frac{\partial}{\partial z}\right)^q f (z)=
\left(\tfrac{\lambda}{2}\right)^{\vert q\vert} z^p\int_{{\mathbb C}^n}f(w)
{\bar w}^q e^{\lambda z {\bar w}/2}
e^{-\lambda \vert
w\vert^2/2}d\mu_{\lambda}(w).\end{equation*}
This shows that the kernel of $A_{pq}$ is
\begin{equation*}k_{A_{pq}}(z,w)=\left(\frac{\lambda}{2}\right)^{\vert q\vert}z^p{\bar w}^q e^{\lambda z
{\bar w}/2}.\end{equation*}

By the binome formula, we have
\begin{align*} (w+z)^p&=\sum_{k\leq p}\binom{p}{k}z^{p-k}w^k;\\
({\bar z}-{\bar w})^q&=\sum_{l\leq q}\binom{q}{l}(-{\bar w})^l {\bar z}^{q-l}. \end{align*}

Hence we get
\begin{equation*}k_{A_{pq}}(z+w,z-w)=\left(\frac{\lambda}{2}\right)^{\vert q\vert}
\sum_{k\leq p}\sum_{l\leq q}\binom{p}{k}\binom{q}{l}z^{p-k}{\bar z}^{q-l}w^k
(-{\bar w})^l e^{\lambda  (z+w)
({\bar z}-{\bar w})/2}.\end{equation*}

Consequently, we see that the integral in Eq. \ref{eq:intWsym} is convergent and, by taking into account the relation
\begin{equation*}\int_{{\mathbb C}^n}w^k{\bar w}^l e^{-\lambda \vert w\vert^2}d\mu_{\lambda}(w)=2^{-n}\lambda^{-\vert k\vert }k!\delta_{kl},\end{equation*}
for each $k,l\in {\mathbb N}^n$, we obtain the result.
\end{proof}

We denote by ${\mathfrak h}_n$ the Lie algebra of $H_n$. 

\begin{corollary} \label{Cor:Wdpirho} Let $X=((a, {\bar a}), c) \in  \mathfrak h$. Then we have
\begin{equation*}W(d\rho_{\lambda} (X))(z)=i\lambda c+ \frac{\lambda}{2}({\bar a}z-a{\bar z})
\end{equation*} for each $z\in {\mathbb C}^n$.
\end{corollary}

\begin{proof} Let $e_1,e_2,\ldots,e_n$ be the standard basis vectors of ${\mathbb C}^n$.
For $j=1,2,\ldots,n$, let ${\tilde X}_j=((e_j,e_j),0)$ and ${\tilde Y}_j=((ie_j,-ie_j),0)$. Then by differentiating the formula for $\rho_{\lambda}$ (see Section \ref{sec:2}), we get
\begin{align*}
(d\rho_{\lambda}({\tilde X}_j)f)(z)&=\frac{\lambda}{2}z_jf(z)-\frac{\partial f}{\partial z_j};\\
(d\rho_{\lambda}({\tilde Y}_j)f)(z)&=-\frac{\lambda}{2}iz_jf(z)-i\frac{\partial f}{\partial z_j},
\end{align*}
for $j=1,2,\ldots,n$ and $f\in {\mathcal F}_{\lambda}$.

But, as a particular case of the preceding proposition, we have
\begin{equation*}W\left(\frac{\partial}{\partial z_j}\right)=\frac{\lambda}{2}\bar{z_j}, \quad 
W(z_j)=z_j, \quad j=1,2,\ldots,n.\end{equation*}

This implies that
\begin{equation*}W(d\rho_{\lambda}({\tilde X}_j))(z)=\frac{\lambda}{2}(z_j-\bar{z_j}), \quad
W(d\rho_{\lambda}({\tilde Y}_j))(z)=-i\frac{\lambda}{2}(z_j+\bar{z_j})\end{equation*}
for $j=1,2,\ldots,n$, hence the result.
\end{proof}

From Proposition \ref{prop:Wdiff}, we immediately deduce the following proposition.

\begin{proposition} \label{prop:star} \begin{enumerate}
\item The map $W$ is an isomorphism from the space $\mathcal D$ of all differential operators on $\mathcal F$ with polynomial coefficients onto ${\mathbb C}[z,\bar{z}]$;

\item We define an associative product $\ast$ on ${\mathbb C}[z,\bar{z}]$ by
\begin{equation*} W(A)\ast W(B)=W(AB);\quad A, B {\in \mathcal D}.\end{equation*}

\end{enumerate} \end{proposition}

\section{The metaplectic representation and the extended metaplectic representation}
\label{sec:4}
Here we introduce the metaplectic representation and the extended metaplectic representation.
We follow \cite{Fo}, see also \cite{CaComp, CaExt}.

Let $S:=Sp(n,{\mathbb C})\cap SU(n,n)$. Let $U:=\left(\begin{smallmatrix} I_n&iI_n\\
I_n&-iI_n\end{smallmatrix}\right)$. Then
the map $M\rightarrow UMU^{-1}$
is an isomorphism from $S$ to $Sp(n,{\mathbb R})$ \cite[p. 175]{Fo}.
Note that $S$ consists of all matrices
\begin{equation*}k=\begin{pmatrix} P&Q\\
{\bar Q}&{\bar P}
\end{pmatrix}, \quad P,Q\in M_n({\mathbb C}),\quad PP^{\star}-QQ^{\star}=I_n,\quad PQ^t=QP^t
\end{equation*}
where the subscript 't' denotes transposition. We also have
\begin{equation*}P^{\star}P-Q^t{\bar Q}=I_n,\quad \quad P^{\star}Q=Q^t{\bar P}.
\end{equation*}
We can see that $P$ is invertible and
that $P^{-1}Q$ and ${\bar Q}P^{-1}$ are symmetric.

We consider the natural action of $S$ on ${\mathbb C}^n$ defined by
\begin{equation*}k(z,{\bar z})=(Pz+Q{\bar z},{\bar Q}z+{\bar P}{\bar z}), \quad k=\left(\begin{smallmatrix} P&Q\\
{\bar Q}&{\bar P}\end{smallmatrix}\right)\in S.\end{equation*}
Then $S$ also acts on $H_n$ via
 
\begin{equation*}k\cdot ((z,{\bar z}),c)=(k(z,{\bar
z}),c).\end{equation*}

The multi-dimensional Jacobi group is the semi-direct product $G:=H_n\rtimes S$ 
with respect to the action of $S$ on $H_n$  \cite{Bern}, \cite{CaPad2}, \cite{Ne}. 
The elements of $G$ can be written as $((z,{\bar
z}),c,k)$ where $z\in {\mathbb C}^n$, $c\in {\mathbb R}$ and $k\in
S$. The multiplication of $G$ is given by
\begin{equation*}((z,{\bar
z}),c,k)\cdot ((z',{\bar z'}),c',k')=((z,{\bar z})+k(z',{\bar
z'}),c+c'+\tfrac{1}{2}\omega ((z,{\bar z}),k(z',{\bar
z'})),kk').\end{equation*}

Since $S$ acts on $H_n$ by group automorphisms, $S$ also acts on the generic representations of $H_n$ by
\begin{equation*}(k\cdot \rho_{\lambda})(h):=\rho_{\lambda}(k^{-1}\cdot h),
\quad k\in S, h\in H_n.\end{equation*}

Now, fix $\lambda >0$. Let $k\in S$. The two generic representations $k^{-1}\cdot \rho_{\lambda}$
and $\rho_{\lambda}$ of $H_n$ have the same central character hence,
by the Stone-von Neumann
theorem, these representations are unitarily equivalent, that is, there exists a unitary operator
$A_k$ of ${\mathcal F}_{\lambda}$ (defined up to a unit complex number) such that
\begin{equation}\label{eq:Ak}\rho_{\lambda}(k\cdot h)=A_k\rho_{\lambda} (h)A_k^{-1}\end{equation}
for each $h\in H_n$. 

Eq. \ref{eq:Ak} can be formulated in terms of kernels.

\begin{proposition} \label{prop:relatker} \rm {\cite{CaComp}} 
Let $k\in S$. Then the operator $A_k$ 
on ${\mathcal F}_{\lambda}$ satisfies Eq. \ref{eq:Ak} if and only if
its kernel $a_k(z,w):=k_{A_k}(z,w)$ satisfies the relation
\begin{equation}\label{eq:relatker}
\exp  \left( -\tfrac{\lambda}{4}\vert kz_0\vert^2+\tfrac{\lambda}{2}\overline{kz_0}z\right)a_k(z-kz_0,w)
=\exp \left( -\tfrac{\lambda}{4}\vert z_0\vert^2-\tfrac{\lambda}{2}\bar{w}z_0\right)
a_k(z, w+z_0)
\end{equation}
for each $z_0,z$ and $w$ in ${\mathbb C}^n$.
\end{proposition}

\begin{proof} Let $k\in S$ and $h=((z_0,{\bar z}_0),0)\in H_n$. The result is easily obtained by combining the relation
\begin{equation*}(A_kf)(z)=\int_{{\mathbb C}^n}a_k(z, w)f(w)\,
e^{-\lambda \vert
w\vert^2/2}\,d\mu_{\lambda} (w).
\end{equation*} 
with the formulas for $\rho_{\lambda}(h)$ and $\rho_{\lambda}(k\cdot h)$.
\end{proof}

In \cite{CaComp}, we followed a suggestion of \cite[p. 533]{Ne} and solved the functional
equation Eq. \ref{eq:relatker} by using the holomorphic representations of $G$. In this way,
we recovered the following result by Bargmann and Itzykson, see \cite{Fo, Barg1, Barg,  Itz}.

\begin{proposition} \label{propsigma}
For each $k=\left(\begin{smallmatrix} P&Q\\
{\bar Q}&{\bar P}\end{smallmatrix}\right)\in S$, let $\sigma(k)$ be the operator
on ${\mathcal F}_{\lambda}$ with kernel
\begin{equation}\label{eq:bk} b_k(z,w)=(\Det P)^{-1/2}\exp \left(\tfrac{\lambda}{4}\left(
z({\bar Q}P^{-1}z)+2(P^{-1}z){\bar w}-{\bar w}(P^{-1}Q{\bar w})\right)\right).
\end{equation}
where $z^{1/2}$ as the principal determination of the square-root. Then we have

\begin{enumerate}
\item For each $k, k'\in S$,  $\sigma(kk')=\pm \sigma(k)\sigma(k')$;
\item For each $k\in S$, $\sigma(k)$ is unitary;
\item For each $k\in S$ and $h\in H_n$,  $\rho_{\lambda}(k\cdot h)\sigma(k)=
\sigma(k)\rho_{\lambda}( h)$.
\end{enumerate}
\end{proposition}

\section{Connection between $W$ and classical Weyl correspondence} \label{sec:5}

In this section we introduce the classical Weyl correspondence \cite{Fo, Ho1} from a
Stratonovich-Weyl quantizer \cite{GB} and we relate it to $W$.

We first consider another realization $\rho'_{\lambda}$ of the unitary irreducible representation of $H_n$ with central character
$((0,0),c)\rightarrow e^{i\lambda c}$ called the Schr\"odinger representation and
defined on $L^2({\mathbb R}^n)$ by
\begin{equation*}(\rho'_{\lambda}((a+ib,a-ib),c)\phi)(x)
=\exp \left(i\lambda (c-bx+\tfrac{1}{2}ab)\right)\,\phi(x-a) \end{equation*}
for each $a, b, x \in {\mathbb R}^n$.

Let us introduce the Bargmann
transform $\mathcal B: L^2({\mathbb R}^n)\rightarrow {\mathcal F}_{\lambda}$:
\begin{equation*}({\mathcal B}f)(z)=\left(\tfrac{\lambda}{\pi}\right)^{n/4}\,\int_{{\mathbb R}^n}\,\exp
\left(-\tfrac{\lambda}{4}z^2+\lambda zx-\tfrac{\lambda}{2}x^2\right)
\,\phi(x)\,dx,\end{equation*} 

It is well-known that ${\mathcal B}$ is a (unitary) intertwining operator between $\rho_{\lambda}$ and $\rho'_{\lambda}$  
see for instance 
\cite{Fo}.

Let $R'$ be the parity operator on $ L^2({\mathbb R}^n)$ defined by
\begin{equation*}(R'\phi)(x)=2^n\phi(-x). \end{equation*}
Then we can define the Stratonovich-Weyl quantizer $\Omega'$ on ${\mathbb R}^{2n}$ by
\begin{equation*}\Omega'(a,b):=\rho'_{\lambda}((a+ib,a-ib),0)R'\rho'_{\lambda}((a+ib,a-ib),0)^{-1}. \end{equation*} By an easy computation, we get
\begin{equation*}(\Omega'(a,b)\phi)(x)=2^n\exp \left(2i{\lambda}b(a-x)\right) \phi(2a-x) \end{equation*}
for each $\phi \in L^2({\mathbb R}^n)$.

The classical Weyl correspondence $W'$ associates with each trace class operator $A$ on $L^2({\mathbb R}^n)$ the function 
$W'(A)$ defined on ${\mathbb R}^{2n}$ by 
\begin{equation*} W'(A)(x,y):=\Tr(A\Omega_1(x,y))\end{equation*}
for each $x, y \in {\mathbb R}^n$, see \cite{GB}.

Each trace class operator $A$ on $L^2({\mathbb R}^n)$ is also an Hilbert-Schmidt operator
and is defined by its kernel $k_A\in L^2({\mathbb R}^{2n})$, that is, we have
\begin{equation*}(A\phi)(x)=\int_{{\mathbb R}^n} k_A(x,y)\phi(y)\,dy\end{equation*}
for each $\phi \in  L^2({\mathbb R}^n)$.

We have the following result.

\begin{proposition} \label{propWprime} Let $A$ be a trace class operator $A$ on $L^2({\mathbb R}^n)$ which has
a continuous kernel $k_A$. Then
\begin{enumerate}
\item We have
\begin{equation}\label{eq:w1}W'(A)(x,y)=\int_{{\mathbb R}^n}e^{i\lambda ty} k_A(x+\tfrac{1}{2}t,x-\tfrac{1}{2}t)\,dt \end{equation}
for each $x, y\in {\mathbb R}^n$;
\item (Inversion formula) We  have
\begin{equation}\label{eq:w2} k_A(u,v)=(2\pi)^{-n}\,\int_{{\mathbb R}^n}\,W'(A)(\tfrac{1}{2}(u+v),-{\lambda}^{-1}y)\,
e^{i(u-v)y}\,dy  \end{equation} for each $u, v\in {\mathbb R}^n$. Consequently, we also have
\begin{equation}\label{eq:w3}
(A\phi)(u)=(2\pi)^{-n}\,\int_{{\mathbb R}^{2n}}\,W'(A)(u+\tfrac{1}{2}v, {\lambda}^{-1}y)
e^{iyv}\phi(u+v)\,dy dv \end{equation} for each $\phi \in L^2({\mathbb R}^{n})$;
\item (Unitarity) We have
\begin{equation}\label{eq:w4}
\int_{{\mathbb R}^{2n}}\vert W'(A)(x,y)\vert^2\,dx dy=\left(\tfrac{2\pi}{\lambda}\right)^n
\int_{{\mathbb R}^{2n}}\vert k_A(u,v)\vert^2\,du dv=\left(\tfrac{2\pi}{\lambda}\right)^n \Vert A\Vert_2^2
\end{equation} where $\Vert A\Vert_2$ denotes the Hilbert-Schmidt norm de $A$.
Consequently, $W'$ induces a unitary map from $L^2({\mathbb R}^{2n}, \left(\tfrac{\lambda}{2\pi}\right)^n dxdy)$ onto the space of all Hilbert-Schmidt operators on 
$L^2({\mathbb R}^{n})$.
\end{enumerate}
\end{proposition}

\begin{proof} 1) Let $A$ be a trace class operator $A$ on $L^2({\mathbb R}^n)$ which has
a continuous kernel $k_A$. Let $(x,y)\in {\mathbb R}^{n}$. The kernel of $A\Omega'(x,y)$ is given by
\begin{equation*}k'(t,s):= 2^n\exp \left(2i\lambda y(s-x)\right)k_A(t,2x-s).\end{equation*}
Then, by Mercer's theorem, we have
\begin{align*} W'(A)(x,y)&=\int_{{\mathbb R}^{n}}\,k'(t,t)\,dt\\
&=2^n\,\int_{{\mathbb R}^{n}}\,e^{2i\lambda (t-x)y}\,k_A(t,2x-t)\,dt\\
&=2^n\,\int_{{\mathbb R}^{n}}\,e^{2i\lambda ty}\,k_A(x+t,x-t)\,dt
\end{align*} for each $x, y\in {\mathbb R}^n$,
hence the result by the change of variables $t\rightarrow  t/2$.

2) Eq. \ref{eq:w2} follows from Eq. \ref{eq:w1} by the Fourier inversion theorem.

3) This is an immediate consequence of the Plancherel theorem. 
\end{proof}

Note that   Eq. \ref{eq:w3} corresponds to the usual formula for the inverse
classical Weyl transform, see \cite{CR1, Ho1}. Now we indicate how $W'$ can be connected to $W$.

\begin{proposition} \label{prop2W} Let $A$ be a trace class operator  on $L^2({\mathbb R}^{n})$. Then for each
$x, y\in {\mathbb R}^{n}$, we have
\begin{equation*}W'(A)(x,y)=W({\mathcal B}A{\mathcal B}^{-1})(x+iy).\end{equation*}
\end{proposition}

\begin{proof} Note that ${\mathcal B}R'=R{\mathcal B}$. Let
$A$ be a trace class operator on $L^2({\mathbb R}^{n})$. Then for each
$x,y\in {\mathbb R}^{n}$, we have 
\begin{align*}
W'(A)(x,y)=&\Tr(A\Omega'(x,y))=\Tr(A\rho'_{\lambda}((x+iy,x-iy),0)R'\rho'_{\lambda}
((x+iy,x-iy),0)^{-1})\\
=&\Tr(A\rho'_{\lambda}((x+iy,x-iy),0){\mathcal B}^{-1}R{\mathcal B}\rho'_{\lambda}((x+iy,x-iy),0)^{-1})\\
=&\Tr(A{\mathcal B}^{-1}\rho_{\lambda}((x+iy,x-iy),0)R\rho_{\lambda}((x+iy,x-iy),0)^{-1}{\mathcal B})\\
=&\Tr ({\mathcal B}A{\mathcal B}^{-1}\Omega(x+iy)).
\end{align*}
\end{proof}

\section{Covariance: generalities} \label{sec:6}
In this section, we study covariance properties of $W$. In particular, we prove that covariance
of $W$ with respect to $\sigma$ characterizes $\sigma$ in some sense. We begin by giving a proof of the covariance
of $W$ with respect to $\sigma$.

\begin{proposition}\label{propcovWsigma} \begin{enumerate}
\item For each $k\in S$ and each $z\in {\mathbb C}^n$, we have
\begin{equation*}\Omega(kz)=\sigma(k)\Omega (z)\sigma(k)^{-1};\end{equation*}
\item For each trace class operator $A$ on $\mathcal F$, each
$k\in S$ and each $z\in {\mathbb C}^n$, we have
\begin{equation*}W(\sigma(k)^{-1}A\sigma(k))(z)=W(A)(k z).
\end{equation*}\end{enumerate}
\end{proposition}

\begin{proof} We note first that we have
$b_k(-z,w)=b_k(z,-w)$ for each $z, w\in {\mathbb C}^n$, see Eq. \ref{eq:bk}.
Then, recalling that $R$ denotes the parity operator on ${\mathcal F}_{\lambda}$, we can write for each
$f\in {\mathcal F}_{\lambda}$ and each 
$z\in {\mathbb C}^n$:
\begin{align*}(R\sigma&(k)f)(z)=2^n(\sigma(k)f)(-z)\\
&=\int_{\mathbb C}b_k(-z,w)f(w)\,e^{-\lambda \vert w\vert^2/2}\,d\mu_{\lambda}(w)\\
&=\int_{\mathbb C}b_k(z,-w)f(w)\,e^{-\lambda \vert w\vert^2/2}\,d\mu_{\lambda}(w)\\
&=\int_{\mathbb C}b_k(z,w)f(-w)\,e^{-\lambda \vert w\vert^2/2}\,d\mu_{\lambda}(w)\\
&=(\sigma(k)Rf)(z)
\end{align*}
hence $\sigma(k)R=R\sigma(k)$ for each
$k\in S$. This implies that
\begin{align*}\sigma(k)\Omega (z)&\sigma(k)^{-1}=
\sigma(k)\rho_{\lambda}((z,{\bar z}),0)R\rho_{\lambda}((z,{\bar z}),0)^{-1}\sigma(k)^{-1}\\
&=\rho_{\lambda}(k\cdot ((z,{\bar z}),0))\sigma(k)R\sigma(k)^{-1}\rho_{\lambda}(k\cdot ((z,{\bar z}),0))^{-1}\\
&=\rho_{\lambda}(k\cdot ((z,{\bar z}),0))R\rho_{\lambda}(k\cdot ((z,{\bar z}),0))^{-1}\\
&=\rho_{\lambda}((kz, \overline{kz}),0)R\rho_{\lambda}((kz, \overline{kz}),0)^{-1}\\
&=\Omega (kz).
\end{align*}
Thus the first assertion of the proposition is proved. The second assertion follows since $W$ is defined from $\Omega$.
\end{proof}

\begin{proposition}\label{propcovcharact} Let $k\in S$. Let $A_k$ be a bounded operator on
${\mathcal F}_{\lambda}$ such that 
\begin{equation*}\Omega(kz)=A_k\Omega (z)A_k^{-1}\quad 
z\in {\mathbb C}^n. \end{equation*}
Then the kernel $a_k(z,w)$ of $A_k$ satisfies the functional equation Eq. \ref{eq:relatker}. In particular, there exists a scalar $\alpha_k$ such that $A_k=\alpha_k\sigma(k)$.
\end{proposition}

\begin{proof} Let $k\in S$ and $A_k$ as above. Then, for each $f\in {\mathcal F}_{\lambda}$ and each
$z\in {\mathbb C}^n$, we have
\begin{align*}(A_k&\Omega(z_0)f)(z)=\int_{{\mathbb C}^n}a_k(z,w)(\Omega(z_0)f)(w)
e^{-\lambda \vert w\vert^2/2}\,d\mu_{\lambda}(w)\\
&=2^n\, \int_{{\mathbb C}^n}a_k(z,w)\exp \left( \lambda (w{\bar z}_0-\vert z_0\vert^2)\right)\,f(2z_0-w)\,e^{-\lambda  \vert w\vert^2/2}\,d\mu_{\lambda}(w)\\
&=2^n\, \int_{{\mathbb C}^n}a_k(z,2z_0-w)\exp \left( \lambda (-\vert z_0\vert^2+z_0{\bar w})\right)\,f(w)\,e^{-\lambda  \vert w\vert^2/2}\,d\mu_{\lambda}(w) \end{align*}
by the change of variables $w\rightarrow 2z_0-w$. On the other hand, we have
\begin{align*} (\Omega(kz_0)&A_kf)(z)=2^n\exp \left( \lambda(z\overline{kz_0}-\vert kz_0\vert^2)\right)\,(A_kf)(2kz_0-z)\\
&2^n \exp \left( \lambda(z\overline{kz_0}-\vert kz_0\vert^2)\right)\,
\int_{{\mathbb C}^n}a_k(2kz_0-z,w)f(w)\,e^{-\lambda w/2}\,d\mu_{\lambda}(w).
\end{align*}
This implies that 
\begin{equation}\label{eq:tech1} a_k(z, 2z_0-w)\,\exp \left( \lambda (-\vert z_0\vert^2+z_0{\bar w})\right)
=a_k(2kz_0-z,w)\,\exp \left( \lambda(z\overline{kz_0}-\vert kz_0\vert^2)\right)
\end{equation}
for each $z, z_0$ and $w$ in ${\mathbb C}^n$.
In particular, for $z_0=0$, we get $a_k(z,-w)=a_k(-z,w)$ for each $z, w\in {\mathbb C}^n$.

Now we perform the change $z_0\rightarrow z_0/2$, $w\rightarrow -w$ 
in Eq. \ref{eq:tech1}. This gives
\begin{align*}a_k(z,z_0+w)\exp  \left( -\tfrac{\lambda}{4}\vert z_0\vert^2-\tfrac{\lambda}{2}z_0{\bar w}\right)=&\exp  \left( -\tfrac{\lambda}{4}\vert kz_0\vert^2+\tfrac{\lambda}{2}\overline{kz_0}z\right)a_k(kz_0-z, -w)\\
=&\exp  \left( -\tfrac{\lambda}{4}\vert kz_0\vert^2+\tfrac{\lambda}{2}\overline{kz_0}z\right)a_k(z-kz_0, w)
\end{align*}
for each $z, z_0$ and $w$ in ${\mathbb C}^n$.

Then $a_k(z,w)$ satisfies Eq. \ref{eq:relatker}. In particular, $A_k$ intertwines
the unitary irreducible representations $\rho_{\lambda}$ and $k\cdot \rho_{\lambda}$ of $H_n$.
Hence $A_k$ is unique up to scalar. 
\end{proof}

For analogous results for the classical Weyl correspondence, see for instance \cite[Theorem 2 and Proposition 20]{CR1}.

Consider the action of $H_n$ on ${\mathbb C}^n$ given by
\begin{equation*}h\cdot z:=z+z_0,\quad h=((z_0,\bar {z_0}),c_0)\in H_n,\, z\in {\mathbb C}^n. \end{equation*}
Then we can easily establish the covariance of $W$ with respect to $\rho_{\lambda}$.

\begin{proposition}\label{propcovWrho} \begin{enumerate}
\item For each $h\in H_n$ and each $z\in {\mathbb C}^n$, we have
\begin{equation*}\Omega(h\cdot z)=\rho_{\lambda}(h)\Omega (z)\rho_{\lambda}(h)^{-1};\end{equation*}
\item For each trace class operator $A$ on $\mathcal F$, each
$h\in H_n$ and each $z\in {\mathbb C}^n$, we have
\begin{equation*}W(\rho_{\lambda}(h)^{-1}A\rho_{\lambda}(h))(z)=W(A)(h\cdot z).
\end{equation*}\end{enumerate}
\end{proposition}

\begin{proof} Let $h=((z_0,\bar {z_0}),c_0)\in H_n$ and $z\in {\mathbb C}^n$. In order to simplify the computations, let
\begin{equation*}c=c_0+\tfrac{1}{2}\omega( (z,\bar {z}), (z_0,\bar {z_0})). \end{equation*}
Then we have
\begin{align*}\rho_{\lambda}(h)\Omega (z)&\rho_{\lambda}(h)^{-1}\\
=&\rho_{\lambda}(h)\rho_{\lambda}((z,\bar {z}),0)R\rho_{\lambda}((z,\bar {z}),0)^
{-1}\rho_{\lambda}(h)^{-1}\\
=&\rho_{\lambda}((z+z_0,\bar {z}+\bar {z_0}),c)R\rho_{\lambda}((z+z_0,\bar {z}+\bar {z_0}),c)
^{-1}\\
=&\rho_{\lambda}((z+z_0,\bar {z}+\bar {z_0}),0)\rho_{\lambda}((0,0),c)R\rho_{\lambda}((0,0),c)^{-1}
\rho_{\lambda}((z+z_0,\bar {z}+\bar {z_0}),0)^{-1}\\
=&\rho_{\lambda}((z+z_0,\bar {z}+\bar {z_0}),0)R\rho_{\lambda}((z+z_0,\bar {z}+\bar {z_0}),0)^{-1}\\
=&\Omega (h\cdot z)
\end{align*}
since $\rho_{\lambda}(0,0,c)$ is a scalar multiple of the identity operator.

The second assertion of the proposition is a consequence of the first one.
\end{proof}

We obtain an action of $G=H_n\rtimes S$ on ${\mathbb C}^n$ by combining the actions of $S$ and $H_n$ on ${\mathbb C}^n$. For $g=(h,k)\in G$ with $h\in H_n$ and $k\in S$, let
\begin{equation*}g\cdot z=h\cdot (kz), \quad z\in {\mathbb C}^n.\end{equation*}
From Propositions \ref{propcovWsigma} and \ref{propcovWrho}, we deduce the following result.

\begin{proposition}\label{propcovWpi} \begin{enumerate}
\item For each $g\in G$ and each $z\in {\mathbb C}^n$, we have
\begin{equation*}\Omega(g\cdot z)=\pi(g)\Omega (z)\pi(g)^{-1};\end{equation*}
\item For each trace class operator $A$ on ${\mathcal F}_{\lambda}$, each
$g\in G$ and each $z\in {\mathbb C}^n$, we have
\begin{equation*}W(\pi(g)^{-1}A\pi(g)(z)=W(A)(g\cdot z).
\end{equation*}\end{enumerate}
\end{proposition}

\section{Covariance: differential operators} \label{sec:7}.
The invariance results of the preceding section don't work for the differential operators with 
polynomial coefficients on ${\mathcal F}_{\lambda}$ which are not trace class operators, in general. Here we present alternative proofs of covariance for
such operators.

\begin{lemma} \label{lem71} \begin{enumerate}
\item For each $k\in S$, each $X\in {\mathfrak h}_n$ and each $z\in {\mathbb C}^n$
we have
\begin{equation*}W(\sigma(k)^{-1}d\rho_{\lambda}(X)\sigma(k))(z)=W(d\rho_{\lambda}(X))(kz);\end{equation*}
\item More generally, For each $k\in S$, each $X_1,X_2,\ldots,X_m\in {\mathfrak h}_n$ and each $z\in {\mathbb C}^n$
we have \begin{equation*}W(\sigma(k)^{-1}d\rho_{\lambda}(X_1)d\rho_{\lambda}(X_2)\ldots d\rho_{\lambda}(X_m)\sigma(k))(z)=W(d\rho_{\lambda}(X_1)d\rho_{\lambda}(X_2)\ldots d\rho_{\lambda}(X_m))(k z).
\end{equation*}\end{enumerate}
\end{lemma}

\begin{proof} First, we note that the action of $S$ on $H_n$ induces an action of $S$ on 
${\mathfrak h}_n$ which we denote $(k,X)\rightarrow k\cdot X$. More precisely, if $k\in S$ and $X=((a, \bar{a}),c)\in {\mathfrak h}_n$ then we have $k\cdot X=((ka, \overline{ka}),c)$.

By differentiating the relation 
\begin{equation*}\sigma(k)^{-1}\rho_{\lambda}(h)\sigma(k)=\rho_{\lambda}(k^{-1}\cdot h),\quad h\in H_n,\,k\in S,\end{equation*}
we obtain
\begin{equation*}\sigma(k)^{-1}d\rho_{\lambda}(X)\sigma(k)=d\rho_{\lambda}(k^{-1}\cdot X),\quad X\in {\mathfrak h}_n,\,k\in S.\end{equation*}

Now, by Corollary \ref{Cor:Wdpirho}, we have 
\begin{equation*}W(d\rho_{\lambda} (X))(z)=i\lambda c+ \frac{\lambda}{2}({\bar a}z-a{\bar z})\end{equation*}
for $X=((a, {\bar a}), c) \in  {\mathfrak h}_n$ and $z\in {\mathbb C}^n$.

Then, for each $k\in S$, each $X\in {\mathfrak h}_n$ and each $z\in {\mathbb C}^n$
we have
\begin{align*}W(\sigma(k)^{-1}&d\rho_{\lambda}(X)\sigma(k))=W(d\rho_{\lambda}(X))(k^{-1} z)
\\
&=i\lambda c+\frac{\lambda}{2}((\overline{k^{-1}a})z-(k^{-1}a)\bar{z})\\
&=i\lambda c+\frac{\lambda}{2}(\bar{a}(kz)-a(\overline{kz}))\\
&=W(d\rho_{\lambda}(X))(kz)
\end{align*}
since $\omega$ is $S$-invariant. This proves the first assertion of the lemma.

Now, let $k\in S$,  $X_1,X_2,\ldots,X_m\in {\mathfrak h}_n$ and $z\in {\mathbb C}^n$.
We have
\begin{align*}
W(\sigma(k)^{-1}&d\rho_{\lambda}(X_1)\ldots d\rho_{\lambda}(X_m)\sigma(k))(z)\\
=&W(\sigma(k)^{-1}d\rho_{\lambda}(X_1)\sigma(k)\ldots \sigma(k)^{-1}d\rho_{\lambda}(X_m)\sigma(k))(z)\\
=&W(d\rho_{\lambda}(k^{-1}\cdot X_1)\ldots d\rho_{\lambda}(k^{-1}\cdot X_m))(z)\\
=&W(d\rho_{\lambda}(k^{-1}\cdot X_1))(z)\ast \ldots \ast W(d\rho_{\lambda}(k^{-1}\cdot X_m))(z)\\
=&W(d\rho_{\lambda}(X_1))(kz)\ast \ldots \ast W(d\rho_{\lambda}(X_m))(kz)\\
=&W(d\rho_{\lambda}(X_1)\ldots d\rho_{\lambda}(X_m))(kz)
\end{align*}
by using the first assertion of the lemma and also the associative product $\ast$, see Section
\ref{sec:3}.
\end{proof}

Recall that we have denoted by $\mathcal D$ the space of all differential operators with 
polynomial coefficients on ${\mathcal F}_{\lambda}$.
 
\begin{proposition}\label{propcovWsigma2} 
For each $A\in \mathcal D$, each
$k\in S$ and each $z\in {\mathbb C}^n$, we have $\sigma(k)^{-1}A\sigma(k)\in \mathcal D$ and
\begin{equation*}W(\sigma(k)^{-1}A\sigma(k))(z)=W(A)(k z).
\end{equation*}
\end{proposition}

\begin{proof} Note that Assertion 2 of Lemma \ref{lem71} also holds when $X_1,X_2,\ldots ,X_m$ lie in the complexification ${\mathfrak h}_n^c$ of ${\mathfrak h}_n$ and
$d\rho_{\lambda}$ is extended to ${\mathfrak h}_n^c$ by linearity. Then, with the notation
as in the proof of Corollary \ref{Cor:Wdpirho}, we can take $X_r={\tilde X}_{j_r}+i{\tilde Y}_{j_r}$ for $r\leq p$ and $X_r=-{\tilde X}_{j_r}+i{\tilde Y}_{j_r}$ for $p+1\leq r\leq m$.
Thus we get $d\rho_{\lambda}(X_r)=\lambda z_{j_r}$ for $r\leq p$ and $d\rho_{\lambda}(X_r)=2\tfrac{\partial}{\partial z_{j_r}}$ for $p+1\leq r\leq m$.
This gives the covariance property for
\begin{equation*}A=d\rho_{\lambda}(X_1)\ldots d\rho_{\lambda}(X_m)=2^{m-p}\lambda^p
z_{j_1}z_{j_2}\ldots z_{j_p} \frac{\partial}{\partial z_{j_{p+1}}} \frac{\partial}{\partial z_{j_{p+2}}}\ldots \frac{\partial}{\partial z_{j_m}}, \end{equation*}
hence the result.
\end{proof}

Similarly, we can prove covariance of $W$ with respect to $\rho_{\lambda}$ for operators
of $\mathcal D$.

\begin{proposition}\label{propcovWrho2} 
For each $A\in \mathcal D$, each
$h\in H_n$ and each $z\in {\mathbb C}^n$, we have $\rho_{\lambda}(h)^{-1}A\rho_{\lambda}(h)\in \mathcal D$ and
\begin{equation*}W(\rho_{\lambda}(h)^{-1}A\rho_{\lambda}(h))(z)=W(A)(h\cdot z).
\end{equation*}
\end{proposition}

\begin{proof} First, we prove the covariance property for $A= d\rho_{\lambda}(X)$
with $X\in {\mathfrak h}_n$. Let $h=((z_0, \bar{z_0}),c_0)\in H_n$ and $X=((a, \bar{a}), c)\in {\mathfrak h}_n$. Then we can easily verify that
\begin{equation*}\Ad(h)^{-1}X=\bigl((a, \bar{a}), c+\omega ((a, \bar{a}), (z_0,\bar{z_0}))\bigr).\end{equation*}
This implies that
\begin{align*}W(\rho_{\lambda}(h)^{-1}&d\rho_{\lambda}(X)\rho_{\lambda}(h))(z)\\
=&W(d\rho_{\lambda}(\Ad(h)^{-1}X)(z)\\
=&\tfrac{\lambda}{2}(\bar{a}z-a\bar{z})+
i\lambda (c+\omega ((a, \bar{a}), (z_0,\bar{z_0})))\\
=&\tfrac{\lambda}{2}(\bar{a}(z+z_0)-a(\bar{z}+\bar{z_0}))+i\lambda c\\
=&W(d\rho_{\lambda}(X))(z+z_0)\\
=&W(d\rho_{\lambda}(X))(h\cdot z)
\end{align*} by Corollary \ref{Cor:Wdpirho}.
Then the proof can be accomplished by using the same arguments as in the proof
of Lemma \ref{lem71} and Proposition \ref{propcovWsigma2}, in particular by using the associative product $\ast$.
\end{proof}

Combining Proposition \ref{propcovWsigma2} and Proposition \ref{propcovWrho2}, we get the following result.

\begin{proposition}\label{propcovWpi2} 
For each $A\in \mathcal D$, each
$g\in G$ and each $z\in {\mathbb C}^n$, we have $\pi(g)^{-1}A\pi(g)\in \mathcal D$ and
\begin{equation*}W(\pi(g)^{-1}A\pi(g))(z)=W(A)(g\cdot z).
\end{equation*}
\end{proposition}

Let $\mathfrak s$ be the Lie algebra of $S$ and let $\mathfrak g$ be the Lie algebra of $G$.
We give formulas for $W(d\sigma(X))$ for $X\in \mathfrak s$ and $W(d\pi(X))$ for $X\in \mathfrak g$. 

\begin{proposition}\label{propWd} 
\begin{enumerate}
\item For each $X=\bigl(\begin{smallmatrix} A&B\\
{\bar B}&{\bar A} \end{smallmatrix}\bigr)\in {\mathfrak s}$ and each $z\in {\mathbb C}^n$
we have
\begin{equation*}W(d\sigma(X))(z)=
\tfrac{\lambda}{4}(z({\bar B}z)-{\bar z}(B{\bar z}))-\tfrac{\lambda}{2}(Az){\bar z};
\end{equation*}
\item For each $X=((a,\bar{a}),c,Y)\in {\mathfrak g}$ with $Y=\bigl(\begin{smallmatrix} A&B\\
{\bar B}&{\bar A} \end{smallmatrix}\bigr)\in {\mathfrak s}$ and each $z\in {\mathbb C}^n$,
we have
\begin{equation*}W(d\pi(X))(z)=i\lambda c+\tfrac{\lambda}{2}({\bar a}z-a{\bar z})+
\tfrac{\lambda}{4}(z({\bar B}z)-{\bar z}(B{\bar z}))-\tfrac{\lambda}{2}(Az){\bar z}.
\end{equation*} \end{enumerate}
\end{proposition}

\begin{proof} Let $X=\bigl(\begin{smallmatrix} A&B\\
{\bar B}&{\bar A} \end{smallmatrix}\bigr)\in {\mathfrak s}$. 
By differentiating Eq. \ref{eq:bk}, we see that the kernel $b_X(z,w)$ of $d\sigma(X)$
is given by 
\begin{equation}\label{eqbX} b_X(z,w)=\left(-\tfrac{1}{2}\Tr(A)+\tfrac{\lambda}{4}z({\bar B}z)-\tfrac{\lambda}{4}{\bar w}(B{\bar w})-\tfrac{\lambda}{2}(Az){\bar w}\right)\,e^{\lambda z{\bar w}/2}.\end{equation}
Then the computation of $W(d\pi(X))$ can be easily performed via Eq. \ref{eq:intWsym}
by taking into account the following observations.
\begin{enumerate}
\item For each $j=1,2,\ldots,n$, we have
\begin{equation*}\int_{{\mathbb C}^n}\,w_j\, e^{-\lambda \vert w\vert^2}\,d\mu_{\lambda}(w)=
\int_{{\mathbb C}^n}\,\bar{w_j}\, e^{-\lambda \vert w\vert^2}\,d\mu_{\lambda}(w)=0;\end{equation*}
\item Starting from the reproducing property
\begin{equation*}f(z)=\langle f,e_z\rangle_{\mathcal F_{\lambda}}=
\int_{{\mathbb C}^n} e^{\lambda z{\bar w}/2}f(w)e^{-{\lambda} \vert
w\vert^2/2}\,d\mu_{\lambda} (w)\end{equation*}
for $f\in \mathcal F$ and $z\in {\mathbb C}^n$ and differentiating under the integral sign
as in the proof of Proposition \ref{prop:Wdiff}, we obtain
\begin{equation}\label{eqderrpp}\frac{\partial f}{\partial z_j}=\tfrac{\lambda}{2}
\int_{{\mathbb C}^n}{\bar w_j}e^{\lambda z{\bar w}/2}f(w)e^{-\lambda \vert
w\vert^2/2}\,d\mu_{\lambda} (w)\end{equation} for each $j=1,2,\ldots,n$.

By differentiating again, we find
\begin{equation*}\frac{\partial^2f}{\partial z_j\partial z_k}=\left(\tfrac{\lambda}{2}\right)^2
\int_{{\mathbb C}^n} {\bar w_j}{\bar w_k}e^{{\lambda} z{\bar w}/2}f(w)e^{-\lambda \vert
w\vert^2/2}\,d\mu_{\lambda} (w)\end{equation*} for each $j,k=1,2,\ldots,n$.

Changing $\lambda$ to $2\lambda$ and taking $f=1$ we get
\begin{equation*}\int_{{\mathbb C}^n} w_jw_k\,e^{-\lambda \vert w\vert^2/2}
\,d\mu_{\lambda} (w)=\int_{{\mathbb C}^n} \bar{w_j}\bar{w_k}\,e^{-\lambda \vert w\vert^2/2}\,d\mu_{\lambda} (w)=0.\end{equation*}

\item Taking $f(z)=z_k$ and then $z=0$  in Eq. \ref{eqderrpp}, we obtain
\begin{equation*}\delta_{jk}=\tfrac{\lambda}{2}\,\int_{{\mathbb C}^n} \, w_j{\bar w_k}e^{-\lambda \vert
w\vert^2/2}\,d\mu_{\lambda} (w) \end{equation*}
hence
\begin{equation*}\delta_{jk}=\lambda^{n+1}\pi^{-n}\,
\int_{{\mathbb C}^n} w_j\bar{w_k}\,e^{-\lambda \vert w\vert^2}
\,dm(w) \end{equation*}
which allows us to prove that
\begin{equation*}2^n\tfrac{\lambda}{2}\int_{{\mathbb C}^n}(Aw){\bar w}
e^{-\lambda \vert w\vert^2}\,d\mu_{\lambda} (w)=\tfrac{1}{2}\Tr(A).
\end{equation*}
\end{enumerate}

Moreover, for $X=(X_1,X_2)\in \mathfrak g$ with $X_1\in {\mathfrak h}_n$ and $X_2\in
\mathfrak s$, we have $d\pi(X)=d\sigma(X_1)+d\rho_{\lambda}(X_2)$ and the second assertion of the proposition follows from the first assertion and Corollary \ref{Cor:Wdpirho}.
\end{proof}

\section{Parametrization of coadjoint orbits and Stratonovich-Weyl correspondences}  \label{sec:8}
Here we exploit the covariance property of $W$ established in Section \ref{sec:7} in order
to connect $\sigma$ and $\pi$ to some coadjoint orbits of $S$ and $G$, respectively. This allows us to interpret $W$ in terms of Stratonovich-Weyl correspondence \cite{GB, GVS}.
In the particular case $n=1$, similar results can be found in \cite{CaCWJ}.

First we recall a result connecting $\rho_{\lambda}$ to a coadjoint orbit of $H_n$ by means of $W$. This is known for a long time, see, in particular, \cite{CaJAM} and its references and also
\cite{Wild} for the analogous result for $W'$. Note that the coadjoint orbit of $H_n$ in question is the one that is associated with $\rho_{\lambda}$ by the Kirillov-Kostant method of orbits \cite{Kir}.

\begin{proposition}\label{proppsi0} \begin{enumerate}
\item There exists a map $\psi_0:{\mathbb C}^n\rightarrow {\mathfrak h}_n^{\ast}$ such that
\begin{equation*}W(d\rho_{\lambda}(X))(z)=i\langle \psi_0(z), X\rangle\end{equation*}
for each $X\in  {\mathfrak h}_n$ and each $z\in {\mathbb C}^n$. Then we have
\begin{equation*}\psi_0(h\cdot z)=\Ad^{\ast}(h)\,\psi_0(z)\end{equation*}
for each $h\in H_n$ and each $z\in {\mathbb C}^n$;
\item Let $\xi_0\in {\mathfrak h}_n^{\ast}$ defined by $\langle \xi_0, ((a,{\bar a}),c)\rangle=i\lambda c$. Then
$\psi_0$ is a bijection from ${\mathbb C}^n$ onto the orbit of $\xi_0$
for the coadjoint action of $H_n$ on ${\mathfrak h}_n^{\ast}$.
\end{enumerate}
\end{proposition}

\begin{proof} We detail the proof to be complete and above all to show how the covariance of $W$ can be exploited.

Note that for each $z\in {\mathbb C}^n$ the linear form defined on ${\mathfrak h}_n$ by
$X\rightarrow -iW(d\rho_{\lambda}(X))(z)$ is real-valued by Corollary \ref{Cor:Wdpirho}, hence it defines an element $\psi_0( z)$ in ${\mathfrak h}_n^{\ast}$.

By  using covariance of $W$ with respect to $\rho_{\lambda}$, for each $h\in H_n$, $X\in  {\mathfrak h}_n$ and $z\in {\mathbb C}^n$, we have 
\begin{align*}\langle \psi_0(h\cdot z), X\rangle &=-iW(d\rho_{\lambda}(X))(h\cdot z)\\
&=-iW(\rho_{\lambda}(h)^{-1}d\rho_{\lambda}(X)\rho_{\lambda}(h))(z)\\
&=-iW(d\rho_{\lambda}(\Ad(h)^{-1}X))(z)\\
&=\langle \psi_0(z), \Ad(h)^{-1}X\rangle\\
&= \langle \Ad^{\ast}(h)\psi_0(z), X\rangle
\end{align*} hence $ \psi_0(h\cdot z)=\Ad^{\ast}(h)\psi_0(z)$.
The rest of the proposition follows easily.
\end{proof}

Let us identify $S$-equivariantly the dual ${\mathfrak s}^{\ast}$ of $\mathfrak s$ by using the trace form defined by $\langle X, Y\rangle:=\Tr(XY)$ for $X,Y \in \mathfrak s$. Also, we denote by $\mathcal O$  the minimal non-trivial coadjoint orbit of $S$. Note that $\mathcal O$ is the image of the minimal (non-trivial) adjoint orbit  ${\mathcal O}_0$ of $Sp(n, {\mathbb R})$ by the map $X\rightarrow UXU^{-1}$ where $U=\left( \begin{smallmatrix} I_n&iI_n\\I_n&-iI_n\\
\end{smallmatrix}\right)$. Since ${\mathcal O}_0$ consists of all rank-one matrices of 
$sp(n, {\mathbb R})$, we have that ${\mathcal O}$ consists of all rank-one matrices of $\frak s$.

The following result suggests a connection between ${\mathcal O}$ and $\sigma$. This point
has been emphasized by many authors, see in particular \cite{SW, Wo}.

\begin{proposition}\label{proppsi1} \begin{enumerate}
\item Let $\psi_1: {\mathbb C}^n\rightarrow {\mathfrak s}^{\ast}$ defined by
\begin{equation*}W(d\sigma(X))(z)=i\langle \psi_1(z), X\rangle\end{equation*}
for each $X\in {\mathfrak s}$ and each $z\in {\mathbb C}^n$. Then we have
\begin{equation*}\psi_1(k z)=\Ad(k)\,\psi_1(z)\end{equation*}
for each $k\in S$ and each $z\in {\mathbb C}^n$;
\item For each $z\in {\mathbb C}^n$, we have 
\begin{equation*}\psi_1(z)=\tfrac{i\lambda}{4}\begin{pmatrix}z{\bar z}^t& -z z^t\\{\bar z}{\bar z}^t&-{\bar z}z^t \end{pmatrix}.\end{equation*}
Also, the image of $\psi_1$ is ${\mathcal O}\cup (0)$ and the restriction of $\psi_1$ to
${\mathbb C}\setminus (0)$ is a covering of degree $2$ of $\mathcal O$.
\end{enumerate}
\end{proposition}

\begin{proof} Recall that for each $X=\bigl(\begin{smallmatrix} A&B\\
{\bar B}&{\bar A} \end{smallmatrix}\bigr)\in {\mathfrak s}$ and each $z\in {\mathbb C}^n$, we have \begin{equation*}W(d\sigma(X_1))(z)=\tfrac{\lambda}{4}(z({\bar B}z)-{\bar z}
(B{\bar z}))-\tfrac{\lambda}{2}(Az){\bar z},\end{equation*}
see Proposition \ref{propWd}.

But we can write $(Az){\bar z}=\Tr((Az){\bar z}^t)$ and $({\bar B}z) z=\Tr(({\bar B}z) z^t)$
(recall that $z$ is considered as a column vector then $(Az){\bar z}^t$ is a matrix). The formula for $\psi_1$ follows. The rest of the proposition can be easily verified.
\end{proof}

By combining Proposition \ref{proppsi0}  and Proposition \ref{proppsi1} , we obtain the following proposition which connects $\pi$ with a coadjoint orbit of $G$.

Let us denote by $\xi= ((u,{\bar u}),d,Y)$ the element of ${\mathfrak g}^{\ast}$ defined as follows. For each $X=((a, {\bar a}),c, X_1) \in \mathfrak g$, we have
\begin{equation*}\langle (\xi, ( (a, {\bar a}),c, X_1) )\rangle
:=\omega((u,{\bar u}), ((a, {\bar a}))+cd+\Tr(X_1Y).\end{equation*}

\begin{proposition}\label{proppsi} \begin{enumerate}
\item  Let $\psi: {\mathbb C}^n\rightarrow  {\mathfrak g}^{\ast}$ defined by
\begin{equation*}W(d\pi(X))(z)=i\langle \psi(z), X\rangle\end{equation*}
for each $X\in  {\mathfrak g}$ and each $z\in {\mathbb C}^n$. Then we have
\begin{equation*}\psi(g\cdot  z)=\Ad^{\ast}(g)\,\psi(z)\end{equation*}
for each $g\in G$ and each $z\in {\mathbb C}^n$;

\item For each $z\in {\mathbb C}$, we have 
\begin{equation*}\psi(z)=\left( -\lambda (z, {\bar z}),\lambda, \tfrac{i\lambda}{4}\begin{pmatrix}z{\bar z}^t& -z z^t\\{\bar z}{\bar z}^t&-{\bar z}z^t \end{pmatrix}\right).\end{equation*}
The map $\psi$ is a bijection from ${\mathbb C}^n$ onto the orbit ${\mathcal O}(\xi_0)$ of
$\xi_0:=((0,0),\lambda, 0)\in {\mathfrak g}^{\ast}$ for the coadjoint action of $G$.
\end{enumerate}
\end{proposition}

The following definition is taken from \cite{GB, GVS}.

\begin{definition}  \label{def1} Let $G_0$ be a Lie group and
let $\pi_0$ be a unitary representation of $G_0$ on a Hilbert space $\mathcal
H$. Let $M$ be a homogeneous $G_0$-space and $\mu_0$ 
a (suitably normalized) $G_0$-invariant measure on $M$. Then a
Stratonovich-Weyl correspondence for the triple $(G_0,\pi_0, M)$ is an
isomorphism $W_0$ from a vector space of operators on $\mathcal H$ to
a vector space of (generalized) functions on $M$ satisfying the following
properties:

\begin{enumerate}

\item Reality: the function $W_0(A^{\ast})$ is the complex-conjugate of $W_0(A)$;

\item Covariance: we have $W_0(\pi_0 (g)\,A\,\pi_0 (g)^{-1})(x)=W_0(A)(g^{-1}\cdot x)$;

\item Unitarity: we have
\begin{equation*}\int_M\,W_0(A)(x)W_0(B)(x)\,d\mu_0 (x)=\Tr(AB).
\end{equation*}

\end{enumerate} \end{definition}

Now, we can interpret our results within the framework of Definition \ref{def1}.

Let $\nu_{\lambda}$ denote the measure $\psi_{\ast}({\mu}_{\lambda})$ on ${\mathcal O}(\xi_0)$. Also, let ${\mathcal L}_2({\mathcal F}_{\lambda})$ denote the space of all
Hilbert-Schmidt operators on ${\mathcal F}_{\lambda}$. 

\begin{proposition}\label{propSW} \begin{enumerate}
\item The map $W:{\mathcal
L}_2({\mathcal F}_{\lambda})\rightarrow L^2({\mathbb C}^n,\mu_{\lambda})$
is a Stratonovich-Weyl correspondence for the triple $( G,\pi,
{\mathbb C}^n)$;
\item The map $W_1:{\mathcal
L}_2({\mathcal F}_{\lambda})\rightarrow L^2({\mathcal O},\nu_{\lambda})$
defined by $W_1(f)=W(f\circ \psi)$
is a Stratonovich-Weyl correspondence for the triple $( G,\pi,
{\mathcal O})$.
\end{enumerate}
\end{proposition}

\begin{proof}  (1) is a consequence of the covariance of $W$ with respect to $\pi$, see Proposition \ref{propcovWpi} and of the unitarity of  $W:{\mathcal
L}_2({\mathcal F}_{\lambda})\rightarrow L^2({\mathbb C},m_{\lambda})$, see Proposition \ref{propWprime} and Proposition \ref{prop2W} or \cite{CaTs}.

(2) follows from (1).
\end{proof}

\section{Covariance of $W$ and invariants} \label{sec:9}
In this section, we use covariance of $W$ in order to study invariance properties of complex Weyl symbols of some operators.

\begin{proposition} \label{propcovapp}  Let $k\in S$ and $X\in {\mathfrak s}$. Assume that $\Ad(k)X=X$.
Then, for each polynomial $\varphi$, the function $W(\varphi(d\sigma(X)))(z)$ is invariant by $k\rightarrow kz$.
\end{proposition}

\begin{proof} We have just to consider the case $\varphi(z)=z^m$. 
Let $k\in S$ and $X\in {\mathfrak s}$ such that $\Ad(k)X=X$. Then, by using covariance of $W$ with respect to $\sigma$, we have
\begin{align*}W(d\sigma(X)^m)(kz)&=W(\sigma(k)d\sigma(X)^m\sigma(k)^{-1})(z)\\
&=W((\sigma(k)d\sigma(X)\sigma(k)^{-1})^m)(z)\\
&=W(d\sigma(\Ad(k)X)^m)(z)\\
&=W(d\sigma(X)^m)(z).
\end{align*}
This proves the result. Note that in the special case $m=1$ ($\varphi(z)=z$), a direct proof goes as follows. 

Let $X=\bigl(\begin{smallmatrix} A&B\\
{\bar B}&{\bar A}\end{smallmatrix}\bigr)$. Then, by Proposition \ref{propWd}, we have
\begin{align*}W(d\sigma(X))(z)=&
\tfrac{\lambda}{4}(z({\bar B}z)-{\bar z}(B{\bar z}))-\tfrac{\lambda}{2}(Az){\bar z})\\
=&\tfrac{\lambda}{4}
\begin{pmatrix}z&{\bar z}\end{pmatrix}
\begin{pmatrix}-A&-B\\
{\bar B}&-A^t\end{pmatrix}
\begin{pmatrix}z\\{\bar z}\end{pmatrix}.
\end{align*}
Now, since $k\in SU(n,n)$, we have $k^{\star}J_0k=J_0$ where $J_0:=
\bigl(\begin{smallmatrix} I_n&0\\
0&-I_n\end{smallmatrix}\bigr)$ hence $k^{\star}=J_0k^{-1}J_0$. Taking
into account that $A^{\star}+A=0$, we can write
\begin{align*}
k^{\star}&\begin{pmatrix}-A&-B\\
{\bar B}&-A^t\end{pmatrix}k=J_0k^{-1}J_0\begin{pmatrix}-A&-B\\
{\bar B}&{\bar A}\end{pmatrix}k\\
&=J_0k^{-1}\begin{pmatrix}-A&-B\\
-{\bar B}&-{\bar A}\end{pmatrix}k=-J_0X=\begin{pmatrix}-A&-B\\
{\bar B}&-A^t\end{pmatrix}.
\end{align*}
This shows that $W(d\sigma(X))(z)$ is invariant by $z\rightarrow kz$.
Also, we can use the associative product $\ast$ as before in order to deduce from this particular case an alternative proof of the result.
\end{proof}

Let us give some applications of Proposition \ref{propcovapp}.
\vskip 0,5cm
\noindent {\bf Example 1.} Take $X_1=\bigl(\begin{smallmatrix} I_n&0\\
0&-I_n\end{smallmatrix}\bigr)\in {\mathfrak s}$. The stabilizer of $X_1$ for the adjoint action of $S$ is
\begin{equation*}K_1:=\left\{ \bigl(\begin{smallmatrix} P&0\\
0&{\bar P}\end{smallmatrix}\bigr)\,:\, P\in U(n)\right\}\simeq U(n). \end{equation*}
Note that
\begin{equation*}W(d\sigma(X_1))(z)=-\tfrac{\lambda}{2}iz{\bar z}, \quad z\in {\mathbb C}^n.\end{equation*}
By Proposition \ref{propcovapp}, for each polynomial $\varphi$, the function $W(\varphi(d\sigma(X_1)))(z)$ is $K_1$-invariant. Then, by the classical invariant theory
(see for instance \cite[Chapter V]{GW}), $W(\varphi(d\sigma(X_1)))(z)$ can be expressed as a polynomial in $\vert z\vert^2$ hence as a polynomial in $W(d\sigma(X_1))(z)$.
\vskip 0,5cm
\noindent {\bf Example 2.} Take $X_2=\bigl(\begin{smallmatrix} 0&iI_n\\
-iI_n&0\end{smallmatrix}\bigr)\in {\mathfrak s}$. The stabilizer of $X_2$ is
\begin{equation*}K_2:=\left\{ \bigl(\begin{smallmatrix} P&Q\\
{\bar Q}&{\bar P}\end{smallmatrix}\bigr)\in S\,:\, {\bar P}=P,\, {\bar Q}=-Q\right\}. \end{equation*}
We have
\begin{equation*}W(d\sigma(X_2))(z)=-\tfrac{\lambda}{4}i(z^2+{\bar z}^2), \quad z\in {\mathbb C}^n\end{equation*}
and we can verify that, for each polynomial $\varphi$, the function
$W(\varphi(d\sigma(X_2)))(z)$ can be expressed as a polynomial in $z^2+{\bar z}^2$ hence as a polynomial in $W(d\sigma(X_2))(z)$. This is quite similar to the situation in the previous example.
\vskip 0,5cm
\noindent {\bf Example 3.} Let $a_1,a_2,\ldots, a_n$ be nonzero real numbers such that $a_j\not= a_k$ for $j\not= k$. Let
\begin{equation*}X_3=\Diag (ia_1,ia_2,\ldots, ia_n,-ia_1,-ia_2,\ldots,-ia_n)\in 
{\mathfrak s}.\end{equation*}
Then the stabilizer of $X_3$ consists of all matrices
\begin{equation*}\Diag(u_1,u_2,\ldots,u_n,{\bar u_1},{\bar u_2},\ldots, {\bar u_n}),\quad
\vert u_1\vert=\vert u_2\vert=\ldots \vert u_n\vert=1.
\end{equation*}
We have
\begin{equation*}W(d\sigma(X_3))(z)=-\tfrac{\lambda}{2}i\sum_{j=1}^n a_j\vert z_j\vert^2, \quad z\in {\mathbb C}^n.\end{equation*}
Then, for each polynomial $\varphi$, the function
$W(\varphi(d\sigma(X_3)))(z)$ is $K_3$-invariant. Thus, by invariant theory, this function is a polynomial in $\vert z_1\vert^2, \vert z_2\vert^2,\ldots, \vert z_n\vert^2$.
\vskip 0,5cm
Beyond the polynomial case, we can obtain similar results for analytic functions $\varphi$ such that $W(\varphi(d\sigma(X)))(z)$ is well defined for $X\in {\mathfrak s}$. In particular, this is the case for $\varphi=\exp$ where some explicit formulas for $W(\exp(d\sigma(X)))
=W(\sigma(\exp X))$ were presented in \cite{CaComp}. 
Note that, for $X$ as in Example 1, $W(\sigma(\exp X))$ is a function of $W(d\sigma(X))$.
Such phenomenum was already studied in \cite{Der1}, see also \cite{Ho2}.

\end{document}